\documentclass[12pt,oneside,reqno]{amsart}
\usepackage[top=2.5cm,bottom=2.5cm,left=3cm,right=3cm]{geometry}

\usepackage{mathtools}
\usepackage{amssymb}
\IfFileExists{newtx.sty}{
  \usepackage[libertinus]{newtx}
}{
  \usepackage{libertinus}
}
\usepackage{microtype}
\usepackage{mathrsfs}
\DeclareFontFamily{U}{rsfs}{\skewchar\font127 }
\DeclareFontShape{U}{rsfs}{m}{n}{%
  <-6.5> rsfs5
  <6.5-8> rsfs7
  <8-> rsfs10
}{}
\usepackage[mathcal]{eucal}

\usepackage{tikz-cd}
\usepackage{enumitem}
\setlist{itemsep=1pt,topsep=4pt}
\usepackage{graphicx}
\usepackage{comment}
\DeclareMathAlphabet{\mathcalCM}{OMS}{cmsy}{m}{n}

\ifdefined\TectonicCodaTokens
  \PassOptionsToPackage{backend=bibtex}{biblatex}
\else
  \PassOptionsToPackage{backend=biber}{biblatex}
\fi
\usepackage[
  giveninits=true,
  style=alphabetic,
  backref=false,
  url=false,
  doi=false,
  isbn=false
]{biblatex}
\theoremstyle{plain}
\newtheorem{theorem}{Theorem}[section]

\newtheorem{lemma}[theorem]{Lemma}
\newtheorem{corollary}[theorem]{Corollary}
\newtheorem{conjecture}[theorem]{Conjecture}

\theoremstyle{definition}
\newtheorem{definition}[theorem]{Definition}
\newtheorem{example}[theorem]{Example}

\theoremstyle{remark}
\newtheorem{remark}[theorem]{Remark}

\numberwithin{equation}{section}

\usepackage{xcolor}
\definecolor{citeblue}{rgb}{0,0.35,0.75}
\usepackage[
  colorlinks=true,
  linkcolor=citeblue,
  citecolor=citeblue,
  urlcolor=citeblue
]{hyperref}
\usepackage[nameinlink,noabbrev]{cleveref}
\Crefname{theorem}{Theorem}{Theorems}
\Crefname{conjecture}{Conjecture}{Conjectures}
\Crefname{question}{Question}{Questions}

\newcommand{\cO}{\mathcal{O}}

\newcommand{\cD}{\mathcal{D}}
\newcommand{\cE}{\mathcal{E}}
\newcommand{\cF}{\mathcal{F}}
\newcommand{\cG}{\mathcal{G}}

\newcommand{\cK}{\mathcal{K}}
\newcommand{\cL}{\mathcal{L}}
\newcommand{\cM}{\mathcal{M}}

\newcommand{\cP}{\mathcal{P}}

\newcommand{\cT}{\mathcal{T}}

\newcommand{\cV}{\mathcal{V}}

\newcommand{\cZ}{\mathcal{Z}}

\newcommand{\bL}{\mathbf{L}}

\newcommand{\bR}{\mathbf{R}}
\newcommand{\bS}{\mathbf{S}}

\newcommand{\sB}{\mathscr{B}}

\newcommand{\sX}{\mathscr{X}}

\newcommand{\rD}{\mathrm{D}}

\newcommand{\CC}{\mathbb{C}}
\newcommand{\GG}{\mathbb{G}}
\newcommand{\PP}{\mathbb{P}}

\newcommand{\QQ}{\mathbb{Q}}
\newcommand{\ZZ}{\mathbb{Z}}

\newcommand{\bfv}{\mathbf{v}}
\newcommand{\bfu}{\mathbf{u}}

\newcommand{\bfz}{\mathbf{z}}
\newcommand{\bfh}{\mathbf{h}}

\DeclareMathOperator{\rk}{rk}
\DeclareMathOperator{\CH}{CH}
\DeclareMathOperator{\ch}{ch}

\DeclareMathOperator{\Ext}{Ext}

\DeclareMathOperator{\Pic}{Pic}

\DeclareMathOperator{\Supp}{Supp}
\DeclareMathOperator{\length}{length}

\DeclareMathOperator{\Br}{Br}
\DeclareMathOperator{\Spec}{Spec}
\DeclareMathOperator{\End}{End}
\DeclareMathOperator{\Aut}{Aut}

\newcommand{\Q}{\QQ}
\newcommand{\Z}{\ZZ}
\newcommand{\C}{\CC}

\newcommand{\otw}{\mathfrak{o}_{X, \alpha}}
\newcommand{\ocw}{\mathfrak{o}_X}

\DeclareMathOperator{\NS}{NS}
\DeclareMathOperator{\Gr}{Gr}
\DeclareMathOperator{\GL}{GL}

\DeclareMathOperator{\Quot}{Quot}
\DeclareMathOperator{\pr}{pr}

\title{Twisted Beauville--Voisin class is Beauville--Voisin}

\author{Shenxu Li}
\author{Zhiyuan Li}

\makeatletter
\@ifundefined{subjclassname@2020}{%
  \@namedef{subjclassname@2020}{\textup{2020} Mathematics Subject Classification}%
}{}
\makeatother


\thanks{Zhiyuan Li is supported by the NSFC 12425105.
Zhiyuan Li is also a member of LMNS.}

\begin{document}

\begin{abstract}
We prove that for every complex projective K3 surface $X$ and every
Brauer class $\alpha$, the twisted Beauville--Voisin class constructed in \cite{CLZZ} equals the classical Beauville--Voisin class
of $X$ in $\CH_0(X)_{\QQ}$. The proof uses elementary modifications
of stable twisted bundles and Chow relations for isotropic divisors
to show that the discriminant of a suitable bundle is a multiple of
the classical class. As a consequence, the twisted and ordinary
Shen--Yin--Zhao filtrations agree on $\CH_0(M)_{\QQ}$ for smooth
projective Bridgeland moduli spaces $M$ of stable $\alpha$-twisted
objects.
\end{abstract}

\maketitle

\section{Introduction}

\subsection{The (twisted) Beauville--Voisin class}

Let $X$ be a complex projective K3 surface.
Beauville and Voisin \cite{BV} proved that all points lying on
rational curves on $X$ represent the same degree-one class
$\ocw\in\CH_0(X)$, called the \emph{Beauville--Voisin class}.
A point $x\in X$ is called a \emph{Beauville--Voisin point}
if $[x]=\ocw$.
Divisor intersections and the second Chern class of $X$ are related
to this class by the identities
\[
  D_1\cdot D_2=\deg(D_1\cdot D_2)\ocw,
  \qquad
  c_2(X)=24\ocw
\]
for all divisors $D_1,D_2$ on $X$.
These identities give rise to the \emph{Beauville--Voisin ring}
\[
  \mathrm{BV}(X)
  =
  \CH^0(X)_{\QQ}
  \oplus\CH^1(X)_{\QQ}
  \oplus\QQ\ocw
  \subseteq\CH^*(X)_{\QQ}.
\]
This ring plays an important role in the study of algebraic cycles on
K3 surfaces. In particular, Huybrechts \cite{HuybrechtsChow} proved that
Fourier--Mukai equivalences between projective K3 surfaces
preserve their Beauville--Voisin rings as additive subgroups.

The study of Beauville--Voisin classes has subsequently been extended
to twisted K3 surfaces.
Let $(X,\alpha)$ be a twisted K3 surface with $\alpha\in\Br(X)$.
In \cite{CLZZ},
Chen--Li--Zhang--Zhang constructed the
\emph{twisted Beauville--Voisin class}
$$\otw=\frac{1}{r}c_2(\cF)
  +
  \left(1-\frac{\deg c_2(\cF)}{r}\right)\ocw\in\CH_0(X)_{\QQ}$$
using a stable twisted vector bundle $\cF$ of rank $r>0$ lying on
a constant cycle Lagrangian subvariety as in \cite[Definition~4.1]{CLZZ}.
An object $\cF\in D^b(X,\alpha)$ is called \emph{Beauville--Voisin}
if it represents a point with a rational equivalence orbit
of dimension $\frac12\dim M$ in a smooth projective
Bridgeland moduli space $M$. They proved that the resulting degree-one
class is independent of the choices involved in its construction.

Chen--Li--Zhang--Zhang \cite{CLZZ} conjectured that the twisted
Beauville--Voisin class agrees with the class defined by
rational curves on the underlying K3 surface.

\begin{conjecture}\label{conj:twisted-bv}
Let $X$ be a complex projective K3 surface and let
$\alpha\in\Br(X)$.
Then
\begin{equation}\label{eq:intro-bv-conjecture}
  \otw=\ocw
  \qquad\text{in }\CH_0(X)_{\QQ}.
\end{equation}
\end{conjecture}

If a moduli space $M$ admits the auxiliary family required in the
proof of \cite[Theorem~1.4]{CLZZ}, the comparison established there
shows that the conjecture implies
$c_2(\cE)\in\QQ\ocw$ for every Beauville--Voisin object $\cE\in M$.

\subsection{The main result}

Conjecture \ref{conj:twisted-bv} has been established in the following cases:
\begin{itemize}
  \item the Brauer class $\alpha$ is trivial
  \cite{SYZ};
  \item $X$ is a general genus-two K3 surface and $\alpha$
  is the specific order-two Brauer class associated with
  a double EPW quartic
  \cite[Theorem 4.6]{MazzantiTwisted}.
\end{itemize}
The Bloch--Beilinson conjecture provides further evidence.
When $(X,\alpha)$ is defined over $\overline{\QQ}$,
the class $\mathfrak{o}_{X,\alpha}$ also descends to $\overline{\QQ}$.
The equality predicted by this conjecture
$\CH_0(X_{\overline{\QQ}})_{\QQ}=\QQ\ocw$
implies \eqref{eq:intro-bv-conjecture}
\cite[Remark 4.5]{CLZZ}.

One approach to Conjecture~\ref{conj:twisted-bv} is based on the
generalized Franchetta conjecture
\cite[Question 5.3]{OGrady}
\cite[Conjecture 1.3]{FLVFranchetta}.
For a family of polarized K3 surfaces satisfying the Franchetta
property, every generically defined zero-cycle on a fiber
is a multiple of its Beauville--Voisin class.
Thus, if $\mathfrak{o}_{X,\alpha}$ is generically defined in such a family,
the asserted equality follows from its degree-one normalization.
This approach is discussed in 
\cite{CLZZ,MazzantiTwisted}  and underlies the nontrivial
case described above.

In this paper, we establish the conjecture in full generality. The main result is the
following theorem.

\begin{theorem}\label{thm:main}
Conjecture \ref{conj:twisted-bv} holds for every twisted K3 surface $(X,\alpha)$.
\end{theorem}

The proof is motivated by the observation that, for an
untwisted Beauville--Voisin vector bundle $\cE\in D^b(X)$, the Chern
classes of $\End(\cE)$ belong to the Beauville--Voisin ring
$\mathrm{BV}(X)$.
We establish this property geometrically for a suitable
twisted Beauville--Voisin bundle, without assuming the
generalized Franchetta conjecture.
More precisely, we construct a twisted Beauville--Voisin
vector bundle $\cE\in  D^b(X,\alpha)$ of positive rank $r$ such that
\[
  \Delta(\cE):=c_2(\End\cE)\in\mathrm{BV}(X).
\]
The discriminant identity
\[
  \Delta(\cE)
  =
  2r\,c_2(\cE)-(r-1)c_1(\cE)^2
\]
implies that $c_2(\cE)$ also belongs to $\mathrm{BV}(X)$.
The point representing $\cE$ lies on a rational curve in its twisted Fourier-Mukai partner of stable twisted bundles. This curve is a constant cycle
Lagrangian, so the defining formula for $\mathfrak{o}_{X,\alpha}$ gives
\[
  c_2(\cE)-r\mathfrak{o}_{X,\alpha}\in\QQ\ocw.
\]
Consequently, $\mathfrak{o}_{X,\alpha}\in\QQ\ocw$, and hence $\mathfrak{o}_{X,\alpha}=\ocw$.

\subsection{Filtrations on zero-cycles of moduli spaces}

Let $M=M_\sigma(X,\alpha,\bfv)$ be a nonempty smooth projective moduli
space of stable objects in $D^b(X,\alpha)$, where $\bfv$ is primitive
and $\sigma$ is $\bfv$-generic. Write $\dim M=2n\geq 2$ and let
$0\leq i\leq n$. Voisin's filtration \cite{VoisinFiltration} is defined
in terms of rational equivalence on $M$. For $x\in M$, let
$\cO_x=\{y\in M\mid [y]=[x]\text{ in }\CH_0(M)\}$ be its orbit.
With increasing indices, the $i$-th step is
\[
  \bS_i^{\mathrm V}\CH_0(M)_{\QQ}
  =\bigl\langle [x]\mid x\in M,\ \dim\cO_x\geq n-i\bigr\rangle_{\QQ}.
\]

The Shen--Yin--Zhao filtrations use O'Grady's filtration on $X$
\cite{OGrady}. For the normalized Chern classes of twisted objects,
we use the rational-degree version
\[
  \bS_i(X)_{\QQ}
  =\bigl\{[z]+q\ocw\mid z\text{ is an effective zero-cycle on }X,\
                          \deg z=i,\ q\in\QQ\bigr\}.
\]
For $\cE\in M$, write $[\cE]$ for the class of the corresponding point
in $\CH_0(M)_{\QQ}$. The ordinary Shen--Yin--Zhao filtration
\cite{SYZ} and the twisted filtration of Chen--Li--Zhang--Zhang
\cite{CLZZ} are given, respectively, by
\[
  \begin{aligned}
  \bS_i^{\mathrm{SYZ}}\CH_0(M)_{\QQ}
    &=\bigl\langle [\cE]\mid \cE\in M,\
        c_2(\cE)\in\bS_i(X)_{\QQ}\bigr\rangle_{\QQ},\\
  \bS_i^{\mathrm{tw-SYZ}}\CH_0(M)_{\QQ}
    &=\bigl\langle [\cE]\mid \cE\in M,\
        c_2(\cE)-\rk(\cE)\mathfrak{o}_{X,\alpha}
        \in\bS_i(X)_{\QQ}\bigr\rangle_{\QQ}.
  \end{aligned}
\]

By Theorem~\ref{thm:main}, the correction term is $\rk(\cE)\ocw$.
Subtracting it changes only the coefficient $q$ in $[z]+q\ocw$, so
the twisted and ordinary Shen--Yin--Zhao filtrations agree. Combining this equality with the
comparison of Chen--Li--Zhang--Zhang \cite[Proposition~4.6 and \S5.3]{CLZZ}
gives the following corollary.

\begin{corollary}\label{cor:intro-moduli-filtration}
Suppose that $(X,\alpha)$ admits a twisted Beauville--Voisin bundle of rank
$\operatorname{ord}(\alpha)$ in $\rD^b(X,\alpha)$. Then
\[
  \bS_i^{\mathrm{SYZ}}\CH_0(M)_{\QQ}
  =
  \bS_i^{\mathrm V}\CH_0(M)_{\QQ}
  \qquad (0\leq i\leq n)
\]for any $M$.
\end{corollary}

\begin{remark}
If $\rho(X)\geq 4$, such a twisted Beauville--Voisin bundle exists for every
$\alpha\in\Br(X)$. For Brauer
classes of order at most two, the lemma applies in every Picard rank (see Lemma~\ref{lem:period-auxiliary}).
\end{remark}

\subsection{Organization of the paper}
In Section~\ref{sec:inputs}, we review the twisted Mukai lattice, the Mukai
morphism for moduli spaces of twisted sheaves, and the Chow relation
for isotropic divisors. In Section~\ref{sec:pushforwards}, we compute
pushforwards of powers of a normalized determinant class on relative
punctual Quot schemes. In Section~\ref{sec:proof}, we apply these
formulas to elementary modifications of a family of stable twisted
bundles parametrized by a rational curve. The resulting identity for
the discriminant of a fibre proves Theorem~\ref{thm:main}.

\subsection*{History and AI disclosure}
The starting point of this paper was our proof of
Theorem~\ref{thm:main} in the special case where
$D^b(X,\alpha)\simeq D^b(X')$ for some untwisted K3 surface $X'$.
As explained in the final remark, our original approach was to
compute the discriminant of a spherical bundle by combining
elementary modifications parametrized by a relative Grassmannian
with a Chow relation for isotropic divisors. The main difficulty
to extending this approach to the general case was that the
Grassmannian construction no longer yielded a parameter space
of the required dimension.

The key idea for treating the case where $D^b(X,\alpha)$
contains no spherical objects was suggested by an LLM.
It consists of replacing the relative Grassmannian by a
relative punctual Quot scheme, thereby overcoming the
dimension constraint. Much of the resulting construction
of elementary modifications in Sections~\ref{sec:pushforwards}
and~\ref{sec:proof} was also based on suggestions from the LLM.

The authors take full responsibility for the contents of this
paper, including the correctness of all arguments and results.

\subsection*{Acknowledgements}

The authors thank Ruxuan Zhang for helpful discussions.

\section{Preliminaries on twisted K3 surfaces}\label{sec:inputs}

In this section, we recall the basic results for Bridgeland moduli spaces of twisted objects on K3 surfaces and Mukai morphisms.

\subsection{Twisted derived categories and Mukai lattices}

Let $X$ be a complex projective K3 surface and let
$\alpha\in\Br(X)$. Let $\pi: \sX \rightarrow X$ be a corresponding $\mu_m$-gerbe.
We denote by $D^b(X,\alpha)$ the bounded derived category of coherent
$\alpha$-twisted sheaves, viewed as sheaves of weight one on $\sX$.

For a twisted sheaf or a virtual twisted $K$-class, we use the
normalized Chern character and Chern classes defined in
\cite[\S 2.2]{CLZZ}. With rational coefficients, pullback induces an isomorphism
\[
 \pi^*: \CH^*(X)_\Q\overset{\cong}{\rightarrow}\CH^*(\sX)_\Q.
\]
The normalized class $\ch(\cE)$ pulls back to the ordinary
Chern character of the corresponding sheaf on $\sX$.

We follow the convention in \cite{HS, HMS}. Fix a rational $B$-field lift $\mathsf B \in \NS(X)^\perp$ of $\alpha$.
The twisted Mukai lattice $\widetilde H(X, \alpha)$ is
\[
 \widetilde H(X,\Z)
 =H^0(X,\Z)\oplus H^2(X,\Z)\oplus H^4(X,\Z),
\]
equipped with the Mukai pairing
\[
 \langle (r,c,s),(r',c',s')\rangle
 =c\cdot c'-rs'-r's
\]
and the weight-two Hodge structure determined by
\[
 \widetilde H^{2,0}(X, \alpha)
 =e^{\mathsf B}H^{2,0}(X).
\]
Its algebraic part is
\[
 \widetilde H_{\rm alg}(X, \alpha)
 =
 \left\{
 (r,c,s)\in\widetilde H(X,\Z)
 \;\middle|\;
 c-r\mathsf B\in\NS(X)_\Q
 \right\}.
\]

We suppress $\mathsf B$ in the notation and write $\bfv(\cE)$
for the $\mathsf B$-twisted Mukai vector of $\cE$.
The Mukai vector identifies the numerical Grothendieck group
with the algebraic Mukai lattice:
\[
 K_{\rm num}(X, \alpha)
 \overset{\cong}{\rightarrow}
 \widetilde H_{\rm alg}(X, \alpha),
 \qquad [\cE]\longmapsto \bfv(\cE),
\]
with
\[
 \langle\bfv(\cE),\bfv(\cF)\rangle=-\chi(\cE,\cF).
\]

\subsection{Moduli spaces of twisted sheaves}

Let $\bfv\in\widetilde H_{\mathrm{alg}}(X, \alpha)$ be primitive of positive
rank, with $\bfv^2=2n-2\geq 0$. For a $\bfv$-generic ample divisor $H$,
write $M=M_H(X, \alpha,\bfv)$ for the moduli space of $H$-Gieseker-stable
twisted sheaves with Mukai vector $\bfv$.

\begin{theorem}[{\cite{Yoshioka}}]\label{thm:Yosmoduli}
The moduli space $M$ is nonempty, smooth and projective of dimension
$2n$. The Mukai morphism gives an isomorphism
\[
 \theta_\bfv\colon
 \begin{cases}
 \bfv^\perp\cap\widetilde H_{\mathrm{alg}}(X, \alpha) \overset{\cong}{\rightarrow} \Pic(M), & \bfv^2>0,\\[3pt]
 \bigl(\bfv^\perp\cap\widetilde H_{\mathrm{alg}}(X, \alpha)\bigr)/\Z\bfv \overset{\cong}{\rightarrow} \Pic(M), & \bfv^2=0,
 \end{cases}
\]
which preserves the Mukai pairing and the Beauville--Bogomolov
form $q_M$. If $\bfv^2=0$, then $M$ is a K3 surface and $q_M$ is
its intersection form.
\end{theorem}

The map $\theta_\bfv$ is obtained from a (quasi-)universal family by the
following construction. Let $T$ be locally noetherian and let $\cF$
be a $T$-flat $(\alpha\boxtimes\beta)$-twisted coherent sheaf on
$X\times T$, where $\beta\in\Br(T)$. For an $\alpha$-twisted perfect
complex $\cZ$ on $X$, the tensor product
$\cF\otimes^{\mathbf L}\pr_X^*\cZ^\vee$ is
$(1\boxtimes\beta)$-twisted. Its derived direct image is a
$\beta$-twisted perfect complex on $T$. Define
\begin{equation}\label{eq:det-convention}
 \cD_\cF(\cZ)=
 \det\bigl(\bR(\pr_T)_*
   (\cF\otimes^{\mathbf L}\pr_X^*\cZ^\vee)\bigr)^{-1},
\end{equation}
where $\pr_X$ and $\pr_T$ are the projections and the determinant
is taken on the gerbe representing $\beta$. This construction
extends by additivity to $\cZ\in K_0(X, \alpha)_\Q$.

Suppose $\bfv(\cF_t)=\bfv$ and $\bfv(\cZ)=\bfz\in\bfv^\perp_\Q$.
A scalar $\lambda$ acts on each $\Ext^i(\cZ,\cF_t)$ by multiplication
by $\lambda$, and hence on the inverse determinant by
$\lambda^{-\chi(\cZ,\cF_t)} = 1$. Thus $\cD_\cF(\cZ)$ descends to a class
in $\Pic(T)_\Q$.

Applying this construction to a universal twisted family $\cP$
on $X\times M$ gives
\begin{equation}\label{eq:det-mukai}
 \theta_\bfv(\bfz)=c_1\bigl(\cD_\cP(\cZ)\bigr).
\end{equation}

\subsection{Chow groups of moduli spaces}

Let $M=M_H(X, \alpha, \bfv)$ be as above, with $\dim M=2n$.
The following result of Rie{\ss} lifts the
Beauville--Bogomolov relation for isotropic classes to its self-intersection in $\CH^*(M)$.

\begin{lemma}[{\cite[Proposition 2.1 and Corollary 4.7]{Riess}}]\label{lem:Riess}
If $L\in\Pic(M)_\Q$ satisfies $q_M(L)=0$, then
\[
 L^{n+1}=0
 \qquad\text{in }\CH^{n+1}(M)_\Q.
\]
\end{lemma}

The following result has been discussed in \cite{CLZZ}. 
\begin{lemma}\label{lem:period-auxiliary}
Let $r$ be the order of $\alpha$. There is a nonempty moduli space
$N$ of stable $\alpha$-twisted vector bundles of rank $r$ on $X$
with $\dim N\leq 2r-2$. If $r\leq 2$ or $\rho(X)\geq 4$, one can
choose a bundle in $N$ lying on a constant cycle Lagrangian of $N$.
\end{lemma}

\begin{proof}
An integer $a$ occurs as the rank of an algebraic twisted Mukai
vector precisely when $a\mathsf B\in H^2(X,\ZZ)+\NS(X)_{\QQ}$,
or equivalently $a\alpha=0$. Choose an algebraic vector
$\bfv=(r,c,s)$. It is primitive since $r$ is the least positive
rank. Varying $s$ by an integer changes $\bfv^2$ by a multiple of
$2r$, so by evenness we can arrange
\[
   -2\leq \bfv^2\leq 2r-4.
\]
For a generic polarization $H$, Yoshioka's nonemptiness theorem
\cite[Theorem~3.16]{Yoshioka} gives a moduli space
$N=M_H(X, \alpha,\bfv)$ of dimension $\bfv^2+2$. Every sheaf $\cG$ in
$N$ is slope-stable, since a subsheaf of smaller positive rank would
contradict the minimality of $r$. The same argument applies to
$\cG^{\vee\vee}$. If $\cG^{\vee\vee}/\cG$ had length $\ell>0$,
then
\[
   \bfv(\cG^{\vee\vee})^2=\bfv^2-2r\ell<-2,
\]
contradicting Riemann--Roch and simplicity of $\cG^{\vee\vee}$.
Thus every point of $N$ represents a vector bundle.

If $\bfv^2=-2$, the moduli space is a point. If $\bfv^2=0$, it is a
projective K3 surface and any rational curve in it is a constant cycle
Lagrangian. These cases exhaust the possibilities for $r\leq 2$.
Suppose now that $\bfv^2>0$ and $\rho(X)\geq 4$. The orthogonal
complement of $\bfv$ in the algebraic twisted Mukai lattice has
signature $(1,\rho(X))$. By Meyer's theorem it contains a nonzero
integral isotropic vector. Since $(\bfv^2+2)/2<r$, all the hypotheses
of \cite[Proposition~4.3]{CLZZ} hold, giving the desired constant
cycle Lagrangian in $N$.
\end{proof}

\section{Pushforward formulas for elementary modifications}
\label{sec:pushforwards}

In this section, we compute pushforwards of normalized determinant classes on relative punctual Quot schemes.

\subsection{The punctual Quot scheme}\label{subsec:puncquotdef}

Let $X$ be a smooth complex projective surface, $C$ a smooth curve,
and $\cE$ a rank-$r$ bundle on $X\times C$ twisted by a Brauer class
from $X$, represented by $\sB\to X \times C$. Assume $r,\ell\ge 2$.

\begin{definition}
For a locally noetherian test scheme $(x,t):T\to X\times C$, let
$\Gamma_T\subset X\times T$ be the graph of $x$ and $\cE_T=(\operatorname{id}_X\times t)^*\cE$.
The relative punctual Quot functor sends $T$ to
\begin{equation}\label{eq:punctual-functor}
 \left\{\cE_T\twoheadrightarrow\cT \mid \cT\text{ is }T\text{-flat of fibre length }\ell,\quad
 \mathcal I_{\Gamma_T}^{\ell}\cT=0\right\}/\cong ,
\end{equation}
where $\cT$ is a twisted coherent sheaf.
We denote the reduction of the representing scheme by
$p:Q\to X\times C$.
\end{definition}

\begin{example}
At a closed point $(x,t)\in X\times C$, local coordinates at $x$ and a
trivialization of the bundle identify the fibre of $p$ with
\[
 Q_{r,\ell}=\Quot_{\Spec R}(R^{\oplus r},\ell)_{\mathrm{red}},
 \qquad R=\C[z_1,z_2]/(z_1,z_2)^\ell .
\]
Indeed, a length-$\ell$ module supported at the origin is killed by
$(z_1,z_2)^\ell$. Thus $Q_{r,\ell}$ is the reduced punctual Quot scheme
of $\cO_{\mathbb A^2}^{\oplus r}$ at the origin. It is integral and projective of
dimension $q=r\ell-1$ by Ellingsrud--Lehn \cite{EL}.

Viewing quotients of sheaves as quotients of $\CC$-vector spaces yields a closed embedding
\[
    Q_{r, \ell} \rightarrow \Gr(R^{\oplus r}, \ell).
\]
The Pl\"ucker line bundle pulls back to the determinant
of the universal quotient on $Q_{r, \ell}$, which we denote by $\cM$.
\end{example}

\subsection{Pushforwards of the normalized class}\label{subsec:puncquot}

For the universal quotient $\cT$ on $X \times Q$, the pushforward
\[
    \cV = (\pr_Q)_*\cT
\]
is a twisted vector bundle of rank $\ell$. The line bundle $(\det \cV)^{r} \otimes p^*(\det \cE)^{-\ell}$
is defined on $Q$. Dividing its first Chern class by $r$ yields the normalized class
\begin{equation}\label{eq:centerquot}
    \lambda = \lambda(\cV) = c_1(\cV) - \frac{\ell}{r}p^*c_1(\cE),
\end{equation}
which restricted to $c_1(\cM)$ on each fibre. In particular, $p$ is projective.

Here and below, Chern classes refer to those of bundles on the corresponding stacks. We need the following preparation lemma:

\begin{lemma}\label{lem:weight}
Let $Y$ be an integral projective variety of dimension $q$, and
let $\cL$ be an ample $\GG_m$-linearized line bundle.
If the induced projective action is nontrivial, then
\begin{equation}\label{eq:weightpositive}
 \int_Y c_1^{\GG_m}(\cL)^{q+2}=\gamma u^2,
 \qquad \gamma>0,
\end{equation}
where $u$ is the standard generator of $\CH^1(B\GG_m)$.
\end{lemma}

\begin{proof}
Let $\mu_{k,j}$ denote the weights of $H^0(Y,\cL^k)$, counted with
multiplicity, and set $P(k)=\sum_j\mu_{k,j}^2/2$, which is the
degree-two coefficient of $\ch^{\GG_m}(H^0(Y, \cL^k))$.
By equivariant Riemann--Roch (cf.~\cite{EG-RR}) and Serre
vanishing,
\[
 P(k) =\frac{\gamma}{(q+2)!}k^{q+2}+O(k^{q+1}).
\]

For $e \gg 0$, the nontriviality of the projective action ensures the existence of nonzero
eigensections $s_0,s_1\in H^0(Y,\cL^e)$ of distinct weights
$\omega_0,\omega_1$.
For every $m>0$, multiplication by $s_i^m$ induces
an injection $H^0(Y, \cL^{em}) \rightarrow H^0(Y, \cL^{2em})$. Consequently,
\begin{align*}
 4P(2em)
 &\geqslant
 \sum_j\left((\mu_{em,j}+m\omega_0)^2
            +(\mu_{em,j}+m\omega_1)^2\right)\\
 &\geqslant
 \frac{m^2(\omega_0-\omega_1)^2}{2}\,
 h^0(Y,\cL^{em}).
\end{align*}
The lower bound has positive leading coefficient and degree
$q+2$ in $m$. Comparing leading coefficients yields $\gamma>0$.
\end{proof}

\begin{lemma}\label{prop:quotpush}
Suppose that $c_1(T_X)=0$ in $\operatorname{CH}^1(X)_{\mathbb Q}$.
There exist rational numbers $a^\prime \neq 0$, $d^\prime > 0$, and $b^\prime$,
depending only on $r$ and $\ell$, such that
\begin{equation}\label{eq:quot01}
  \begin{aligned}
    p_*(\lambda^q\cap[Q])&=d^\prime, \\
    p_*(\lambda^{q+1}\cap[Q])&=0, \\
    p_*(\lambda^{q+2}\cap[Q])&=a^\prime\Delta(\cE)+b^\prime\pr_X^*c_2(T_X).
  \end{aligned}
\end{equation}
\end{lemma}

\begin{proof}
Let $\mathfrak m$ denote the maximal
ideal of $R$. Set
\[
    G=\GL_r(R)\rtimes\Aut^\prime(R),
\]
where each element of $\Aut^\prime(R)$ is an automorphism $R \rightarrow R$ of $\CC$-algebras preserving $R \twoheadrightarrow R/\mathfrak{m}$. It acts on $Q_{r, \ell}$ and on $\cM$. Over $\sB$, the frames of the truncated algebra of the graph and its rank $r$ module form a $G$-torsor. The associated $Q_{r, \ell}$-bundle is $Q \times_{X \times C} \sB$, with classifying map $\sB \rightarrow BG$.

Since $\ell>1$, evaluation at the origin and the action on
$\mathfrak m/\mathfrak m^2$ give a split surjection
$G\rightarrow\GL_r(\CC)\times\GL_2(\CC)$. Its kernel has a filtration by congruence
subgroups with vector group quotients. Thus
\[
 \CH^*(BG)_\Q \cong \CH^*(B\GL_r \times B\GL_2)_\Q.
\]
Let $\cE_G$ and $\cF_G$ be the bundles associated to the standard
representations of $\GL_r$ and $\GL_2$, which pull back to $\cE$
and $\pr_X^*\Omega_X^1$ under the classifying map, respectively.

For the morphism $\pi:[Q_{r,\ell}/G]\to BG$, set
\[
 \tilde\lambda=c_1^G(\cM)-\frac{\ell}{r}\pi^*c_1(\cE_G), \qquad P_i=\pi_*(\tilde\lambda^{q+i}\cap[Q_{r,\ell}/G]).
\]
By equivariant intersection theory \cite{EG-IT}, each $p_*(\lambda^{q+i}\cap[Q])$ is the pullback of the universal class $P_i$. On a geometric
fibre, $\tilde\lambda$ restricts to $c_1(\cM)$, so
$P_0|_{Q_{r, \ell}}=\int_{Q_{r,\ell}}c_1(\cM)^q=d^\prime>0$.
Tensoring by a line bundle preserves $\tilde\lambda$, so each $P_i$ is invariant under simultaneous translation of the Chern roots of $\cE_G$,
and hence
\[
 P_1=e c_1(\cF_G),\qquad
 P_2=a^\prime\Delta(\cE_G)+s c_1(\cF_G)^2+b^\prime c_2(\cF_G).
\]
Since $c_1(\Omega_X^1)=0$, these formulas yield
\eqref{eq:quot01}.

To determine $a^\prime$, consider the restriction along $\varphi:\GG_m\to G, t\mapsto(\operatorname{diag}(t,t^{-1},1,\ldots,1),
\operatorname{id}_R)$. If $\cL$ denotes the universal line bundle on $B\GG_m$, then
\[
    (B\varphi)^*\cF_G = \mathcal{O}_{B\GG_m}^2, \qquad (B\varphi)^*\cE_G = \cL \oplus \cL^{-1} \oplus \cO_{B\GG_m}^{r-2}.
\]
Under this restriction, $\lambda((B\varphi)^*\cE_G) = c_1^{\GG_m}(\cM)$
and $(B\varphi)^*P_2 = -2a^\prime ru^2$. Since the quotient $R^{\oplus r}\twoheadrightarrow R/(z_1), (a_1, \cdots, a_r) \mapsto a_1 + a_2$ is not fixed by
$\GG_m$, the induced projective action is nontrivial, and
Lemma~\ref{lem:weight} implies $a^\prime \neq 0$.
\end{proof}

\section{Proof of the main theorem}\label{sec:proof}

To prove Theorem~\ref{thm:main}, we construct a family of stable
twisted vector bundles over a rational curve in its twisted Fourier-Mukai partner. 
We use elementary modifications to show that the discriminant of
each fibre belongs to $\QQ\ocw$.

\subsection{Moduli space of slope stable bundles}

We first choose a suitable isotropic vector whose moduli space parametrizes slope-stable twisted bundles. Fix an ample divisor $H$ with $H^2 = 2d$.

\begin{lemma}\label{lem:isotropic-bundles}
There exists a primitive isotropic vector $\bfu \in \widetilde H_{\rm alg}(X, \alpha)$ of positive rank, such that for a polarization $J$ outside the corresponding Gieseker and slope walls, $M_J(X, \alpha, \bfu)$ is a K3 surface parametrizing slope-stable locally free twisted sheaves.
\end{lemma}

\begin{proof}
Choose $m \in \mathbb{N}$ sufficiently large such that $m \mathsf{B} \in H^2(X, \ZZ), m \mathsf{B}^2/2 \in \ZZ$. Set
\[
    \bfu = (r, c, s) = (dm^2, dm^2\mathsf{B} + mH, dm^2\mathsf{B}^2/2 +1).
\]
Then $\bfu \in \widetilde H_{\rm alg}(X, \alpha)$ is a primitive isotropic vector of rank $r \gg 0$. This specific choice of vector excludes roots in $\widetilde H_{\rm alg}(X, \alpha)$ with the same slope as $\bfu$.

For a polarization $J$ outside the locally finite Gieseker and slope
walls, $M_J(X, \alpha, \bfu)$ is a nonempty K3 surface by Theorem~\ref{thm:Yosmoduli}. Let $\cE$ be a sheaf in $M_J(X, \alpha, \bfu)$, and let
$\bfu_i=(r_i,c_i,s_i)$ be the Mukai vectors of its slope-stable
Jordan--H\"older factors. Since $J$ is outside the walls, $c_i/r_i = c/r$, so $\bfu_i^2\geqslant0$. The identity
\[
 0 = \frac{\bfu^2}{r} = \sum_i\frac{\bfu_i^2}{r_i}
\]
implies $\bfu_i^2=0$, and hence $\bfu_i=(r_i/r)\bfu$. Since $\bfu$ is primitive, the filtration consists of a single factor. Finally, the inequality $r > \frac{\bfu^2 + 2}{2}$ implies that $\cE$ is locally free.
\end{proof}

\subsection{Elementary modifications over a rational curve}
\label{subsec:isotropic-family}

Take $\bfu$ as in Lemma~\ref{lem:isotropic-bundles} and set
\[
    \ell=rd,\qquad \bfv=\bfu-\ell (0, 0, 1), \qquad n = r\ell + 1.
\]
The vector $\bfv$ is primitive. Indeed, a prime $p$ dividing $\bfv$
would also divide $r$ and hence $\ell$. It would therefore divide
$\bfu$, contradicting its primitivity. Choose a polarization $J$ satisfying the condition in Lemma~\ref{lem:isotropic-bundles} for $\bfu$ and generic for $\bfv$,
and write $M_\bfu=M_J(X, \alpha, \bfu), M_\bfv=M_J(X, \alpha, \bfv)$.
Here $M_\bfu$ is a K3 surface and $M_\bfv$ is of $K3^{[n]}$-type by Theorem~\ref{thm:Yosmoduli}.

A rational curve in $M_\bfu$ serves as the base of a one-parameter
family of bundles. Set
\[
 \bfh=\left(0,H,\frac{H\cdot c}{r}\right)\in\bfu^\perp_\Q,
 \qquad L_H=\theta_\bfu(\bfh)\in\Pic(M_\bfu)_\Q.
\]
Since $L_H^2=2d>0$, this class has nonzero intersection with an ample
class by the Hodge index theorem. The Bogomolov--Mumford theorem
\cite[\S 2.1]{BV} therefore yields a rational curve with normalization
$\nu:\PP^1 \rightarrow M_\bfu$ with $\kappa=\deg\nu^*L_H\neq0$.

Let $\cP$ be a universal twisted family on $X\times M_\bfu$.
The Brauer class on the parameter space pulls back to zero on
$\PP^1$. Choosing a trivialization gives a family $\cE$ of
$\alpha$-twisted slope-stable bundles on $X\times\PP^1$.
Every $\cE_t$ represents a point on the rational curve
$\nu(\PP^1)\subset M_\bfu$. Since $M_\bfu$ is a surface, this curve
is a constant cycle Lagrangian. Definition~4.1 and Corollary~4.7
of \cite{CLZZ} therefore give
\begin{equation}\label{eq:family-S0}
  c_2(\cE_t)-r\otw=(\deg c_2(\cE_t)-r)\ocw .
\end{equation}
To establish that $c_2(\cE_t) \in \QQ \ocw$, we compute its discriminant using elementary modifications.

Let $p: Q\rightarrow X \times \PP^1$ be the reduced relative punctual Quot scheme
of length-$\ell$ quotients of this family constructed in Section~\ref{subsec:puncquotdef}. The universal quotient sequence on $X\times Q$ is
\begin{equation}\label{eq:isokernel}
 0\longrightarrow\cK\longrightarrow
 (\operatorname{id}_X\times(\pr_{\PP^1} \circ p))^*\cE
 \longrightarrow\cT\longrightarrow0.
\end{equation}
On each fibre, this sequence has the form
\[
 0\longrightarrow\cK_y\longrightarrow\cE_t
 \longrightarrow\cT_y\longrightarrow0,
 \qquad\length(\cT_y)=\ell,\quad\Supp(\cT_y)=\{x\}.
\]
The kernels $\cK_y$ are slope-stable with Mukai vector $\bfv$ because each
$\cE_t$ is slope-stable and the quotients are zero-dimensional.
Therefore it induces a morphism
\[
 j: Q\rightarrow M_\bfv.
\]

\subsection{Pullback of isotropic divisors}
\label{subsec:detquot}

We use the vector $\bfh$ defining $L_H$ to construct two
isotropic divisor classes on $M_\bfv$. The vectors
$\bfh$ and $\bfu+\ell(0,0,1)$ lie in $\bfv^\perp_\Q$, and the divisor classes
\[
 L_\pm=\theta_\bfv\left(
   \bfh\pm\frac{\bfu+\ell(0,0,1)}{r}\right)
\]
are isotropic. Lemma~\ref{lem:Riess} gives
\[
 L_\pm^{n+1}=0\quad\text{in }\CH^{n+1}(M_\bfv)_\Q.
\]
Pulling back these vanishing relations along $j$ and pushing them forward along $p$ yields an identity for the discriminant of $\cE$. The following lemma identifies the pullback class.

\begin{lemma}\label{lem:detofcohformulaforiso}
We have
\begin{equation}\label{eq:plusminusrestriction}
 j^*L_\pm=p^*D \pm \lambda \qquad \text{in } \Pic(Q)_\QQ,
\end{equation}
where
\[
 D = \kappa\pr_{\PP^1}^*c_1(\cO_{\PP^1}(1))-\ell\pr_X^*H, \qquad \lambda =c_1(\cV)-\frac{\ell}{r}p^*c_1(\cE).
\]
The normalized class $\lambda$ is the one defined in \eqref{eq:centerquot}.
\end{lemma}

\begin{proof}
It suffices to establish
\[
 j^*\theta_\bfv(\bfh)=p^*D,\qquad
 j^*\theta_\bfv\bigl(\bfu+\ell(0,0,1)\bigr)=r\lambda.
\]

Let $\cZ\in K_0(X, \alpha)_\Q$ satisfy $\bfv(\cZ) \in \bfv_\Q^\perp$. For the bundle $\cV$ constructed in Section~\ref{subsec:puncquot},
we claim that
\[
 c_1(\cD_{\cT}(\cZ))=-\rk(\cZ)c_1(\cV) + \ell p^*\pr_X^*c_1(\cZ).
\]
Using the notation of Section~\ref{subsec:puncquot}, let $\Gamma \rightarrow X \times Q$ be the graph of $\pr_X \circ p$. The universal quotient $\cT$ on $X \times Q$ is annihilated by the $\ell$th power of the ideal of $\Gamma$. Thus, there exists a thickening $i: \Gamma^{(\ell)} \rightarrow X \times Q$ of $\Gamma$ and a sheaf $\cT_\ell$ on $\Gamma^{(\ell)}$ such that $\cT = i_*\cT_\ell$. Let $\iota: \Gamma \rightarrow \Gamma^{(\ell)}$ denote the closed embedding and set $\cZ^\vee_\ell = i^*\pr_X^*\cZ^\vee$. The composition $f = \pr_Q \circ i$ is finite, and the projection formula gives
\[
    \bR(\pr_Q)_*(\cT \otimes^\bL \pr_X^*\cZ^\vee) = f_*(\cT_\ell \otimes \cZ^\vee_\ell).
\]
Assume that $\cZ$ is a locally free sheaf. Since both $\iota$ and $f$ are homeomorphisms on the underlying topological spaces, there are local isomorphisms
\[
    \psi_i: f^*\iota^*\cZ^\vee_\ell|_{U_i} \rightarrow \cZ^\vee_\ell|_{U_i}, \qquad \iota^*\psi_i = \text{id},
\]
which send $\sum_t a_t(f^*\iota^*e_t)$ to $\sum_t a_te_t$, where $e_t$ is a local frame. Combined with the projection formula, these maps induce isomorphisms
\[
    \Psi_i: f_*(\cT_\ell \otimes \cZ^\vee_\ell)|_{U_i} \rightarrow f_*(\cT_\ell \otimes f^*\iota^*\cZ^\vee_\ell)|_{U_i} \cong \cV \otimes p^*\pr_X^*\cZ^\vee|_{U_i}.
\]
The local isomorphisms $\Psi_i$ may differ on overlaps, whereas their determinants $\det \Psi_i$ agree. Indeed, each $\psi_i$ pulls back to the identity through $\iota$, so the transition automorphisms differ from the identity by nilpotent endomorphisms, that is, $(\psi_j \circ \psi_i^{-1} - \text{id})^\ell = 0$. It follows that $(\Psi_j \circ \Psi_i^{-1} - \text{id})^\ell = 0$. Since $Q$ is reduced, this implies $\det \Psi_j \circ \det \Psi_i^{-1} = \text{id}$. Therefore
\[
    c_1(\cD_\cT(\cZ)) = -c_1(\det (\cV \otimes p^*\pr_X^*\cZ^\vee)),
\]
which establishes the claimed formula. Additivity in \eqref{eq:isokernel} and base change from $X \times \PP^1$ give
\[
 j^*\theta_\bfv(\bfv(\cZ)) = p^*\pr_{\PP^1}^*c_1(\cD_\cE(\cZ)) + \rk(\cZ)c_1(\cV) - \ell p^*\pr_X^*c_1(\cZ).
\]

For $\bfv(\cZ)=\bfh \in \bfu^\perp_\Q \cap \bfv^\perp_\Q$, we have $c_1(\cZ)=H$, and base change from $X \times M_\bfu$ gives
\[
    c_1(\cD_\cE(\cZ))=\nu^*\theta_\bfu(\bfh) = \nu^*L_H.
\]
Combining these formulas proves the first identity. The same base change argument gives
\[
    c_1(\cD_\cE(\cE_t)) = \nu^*\theta_\bfu(\bfu) = 0.
\]

For $\bfv(\cZ) = \bfu + \ell(0, 0, 1)$, a representative is the sum of the class of $\cE_t$ and $\ell$
twisted skyscraper classes supported at a fixed point $x$. The projective bundle formula for $\cE$ gives
\[
 c_1(\cE)=\pr_X^*c_1(\cE_t) + \deg(\cE_x) \pr_{\PP^1}^*c_1(\cO_{\PP^1}(1)),
\]
while the inverse determinant gives
\[
    c_1(\cD_\cE(k(x)^\ell)) = -\ell \deg(\cE_x)c_1(\cO_{\PP^1}(1)).
\]
Combining these formulas proves the second identity.
\end{proof}

\subsection{Computation of the discriminant}
\label{subsec:dis}

The two vanishing relations allow the elimination of the term $p_*\lambda^{n+1}$. Explicitly, since
\[
 (\lambda+p^*D)^{n+1}\cap[Q]
 =(\lambda-p^*D)^{n+1}\cap[Q]=0,
\]
multiplying the second relation by $-1$ and adding it to the first leaves
only odd powers of $p^*D$; since $\dim X \times \PP^1=3$,
the remaining terms are those containing $p^*D$ and $(p^*D)^3$.
Applying $p_*$ and Lemma~\ref{prop:quotpush}, and
dividing by $2(n+1)$, yields
\[
 0 = a^\prime D\Delta(\cE)+b^\prime D\,\pr_X^*c_2(T_X) + \frac{n(n-1)}{6} d^\prime D^3 \qquad\text{in }\CH^3(X \times \PP^1)_\Q.
\]
Fix $t\in\PP^1$. The projective bundle formula gives
\[
\Delta(\cE)=\pr_X^*\Delta(\cE_t)+\pr_{\PP^1}^*c_1(\cO_{\PP^1}(1)) \cdot \pr_X^*\eta, \qquad \eta \in \Pic(X)_\Q.
\]
Substituting $D$ and pushing forward along
$\pr_X$, we obtain
\[
 0 = a^\prime\bigl(\kappa\Delta(\cE_t)-\ell H\eta\bigr)
      +b^\prime\kappa c_2(T_X)+\frac{n(n-1)}{2}d^\prime\ell^2\kappa H^2.
\]
The Beauville--Voisin relations imply that $H\eta$, $H^2$,
and $c_2(T_X)=24\ocw$ belong to $\Q \ocw$.
Since $a^\prime, \kappa \neq0$, the desired conclusion follows.

\begin{remark}
If $D^b(X,\alpha)$ has spherical objects (for instance when $D^b(X,\alpha)\simeq D^b(X')$ for some $X'$), we have a similar but much simpler proof of Conjecture~\ref{conj:twisted-bv}, which is the origin of this paper.  In this case,  we use the Grassmann bundle instead of the punctual Quot scheme to construct the elementary modification. 

More precisely, we can find integers $r, N > 0$ and a spherical bundle $\cE$ which is slope stable of rank $N$ with Mukai vector $\bfu$, such that for $\bfv = r\bfu-(0,0,1)$, $\bfv^\perp\cap\widetilde H_{\mathrm{alg}}(X, \alpha)_\QQ$ contains a rational isotropic vector. We use the elementary modification vector $\bfv$ to compute $\Delta(\cE)$.

Consider the relative Grassmannian
\[
p: G=\Gr_X(r, \cE^\vee) \rightarrow X
\]
parametrizing rank $r$ subbundles of $\cE^\vee$. Each point $U\in p^{-1}(x)$ determines an evaluation sequence
\[
0 \longrightarrow \cK_U \longrightarrow \cE \otimes U \longrightarrow k(x) \longrightarrow 0.
\]
The kernels $\cK_U$ form a flat family of $\alpha$-twisted sheaves parametrized by $G$, and are Gieseker stable with Mukai vector $\bfv$. Therefore it induces a classifying map $j: G \rightarrow M_J(X, \alpha, \bfv)$. 

As in Lemma~\ref{prop:quotpush}, for the normalized Pl\"ucker class $\xi$, there exist non-zero rational numbers $d^{\prime\prime}, a^{\prime\prime}$ such that
\[
 p_*\xi^{r(N-r)}=d^{\prime\prime},\qquad
 p_*\xi^{r(N-r)+1}=0,\qquad
 p_*\xi^{r(N-r)+2}=a^{\prime\prime}\Delta(\cE).
\]

As in Lemma~\ref{lem:detofcohformulaforiso}, there is a rational isotropic divisor $L \in \Pic(M_J(X, \alpha, \bfv))_\QQ$, a non-zero rational number $c$ and a rational divisor $D \in \Pic(X)_\QQ$ such that
\[
j^*L=c \xi+p^*D.
\]
Pulling back $L^{r(N-r)+2} = 0$ along $j$ and pushing it forward along $p$, we obtain $\Delta(\cE) \in \QQ\ocw$. Since $\cE$ is spherical, we get $\otw=\ocw$.
\end{remark}

\printbibliography

@article{BV,
 author = {Beauville, Arnaud and Voisin, Claire},
 title = {On the {Chow} ring of a {K3} surface},
 journaltitle = {J. Algebraic Geom.},
 volume = {13}, year = {2004}, pages = {417--426},
 eprinttype = {arxiv}, eprint = {math/0111146}
}

@misc{CLZZ,
 author = {Chen, Zaiyuan and Li, Zhiyuan and Zhang, Ruxuan and Zhang, Xun},
 title = {Filtrations on the derived category of twisted {K3} surfaces},
 eprinttype = {arxiv}, eprint = {2402.13793},
 year = {2025},
 note = {Version 3}
}

@misc{Yoshioka,
 author = {Yoshioka, Kota},
 title = {Moduli spaces of twisted sheaves on a projective variety},
 eprinttype = {arxiv}, eprint = {math/0411538},
 year = {2006},
 note = {Version 2}
}

@misc{Riess,
 author = {Rie{\ss}, Ulrike},
 title = {On the {Beauville} conjecture},
 eprinttype = {arxiv}, eprint = {1409.3484},
 year = {2014},
 note = {Version 2}
}

@article{EL,
 author = {Ellingsrud, Geir and Lehn, Manfred},
 title = {Irreducibility of the punctual quotient scheme of a surface},
 eprinttype = {arxiv}, eprint = {alg-geom/9704016},
 journaltitle = {Ark. Mat.},
 volume = {37},
 year = {1999},
 pages = {245--254}
}

@article{EG-IT,
 author = {Edidin, Dan and Graham, William},
 title = {Equivariant intersection theory},
 journaltitle = {Invent. Math.}, volume = {131}, year = {1998}, pages = {595--634},
 eprinttype = {arxiv}, eprint = {alg-geom/9609018}
}

@article{EG-RR,
 author = {Edidin, Dan and Graham, William},
 title = {Riemann--Roch for equivariant {Chow} groups},
 eprinttype = {arxiv}, eprint = {math/9905081},
 journaltitle = {Duke Math. J.},
 volume = {102},
 number = {3},
 year = {2000},
 pages = {567--594}
}

@article{HS,
 author = {Huybrechts, Daniel and Stellari, Paolo},
 title = {Equivalences of twisted {K3} surfaces},
 journaltitle = {Math. Ann.},
 volume = {332}, year = {2005}, pages = {901--936},
 eprinttype = {arxiv}, eprint = {math/0409030}
}

@article{OGrady,
 author = {O'Grady, Kieran G.},
 title = {Moduli of sheaves and the {Chow} group of {K3} surfaces},
 journaltitle = {J. Math. Pures Appl.},
 volume = {100}, number = {5}, year = {2013}, pages = {701--718},
 eprinttype = {arxiv}, eprint = {1205.4119}
}

@article{SYZ,
 author = {Shen, Junliang and Yin, Qizheng and Zhao, Xiaolei},
 title = {Derived categories of {K3} surfaces, {O'Grady}'s filtration,
          and zero-cycles on holomorphic symplectic varieties},
 journaltitle = {Compos. Math.},
 volume = {156}, number = {1}, year = {2020}, pages = {179--197},
 eprinttype = {arxiv}, eprint = {1705.06953}
}

@incollection{VoisinFiltration,
 author = {Voisin, Claire},
 title = {Remarks and questions on coisotropic subvarieties and
          0-cycles of hyper-{K\"ahler} varieties},
 editor = {Faber, Carel and Farkas, Gavril and van der Geer, Gerard},
 booktitle = {{K3} Surfaces and Their Moduli},
 series = {Progress in Mathematics},
 volume = {315},
 publisher = {Birkh\"auser},
 year = {2016},
 pages = {365--399},
 doi = {10.1007/978-3-319-29959-4_14},
 eprinttype = {arxiv}, eprint = {1501.02984},
 note = {Numbering refers to the arXiv version}
}

@article{FLVFranchetta,
 author = {Fu, Lie and Laterveer, Robert and Vial, Charles},
 title = {The generalized {Franchetta} conjecture for some hyper-{K\"ahler} varieties},
 journaltitle = {J. Math. Pures Appl.},
 volume = {130}, year = {2019}, pages = {1--35},
 doi = {10.1016/j.matpur.2019.01.018},
 note = {With an appendix by the authors and Mingmin Shen}
}

@misc{MazzantiTwisted,
 author = {Mazzanti, Carl},
 title = {Zero-cycles on Moduli Spaces of Twisted Sheaves and
          Applications to Double {EPW} Quartics},
 year = {2026},
 eprinttype = {arxiv}, eprint = {2605.18245},
 version = {1}
}

@article{HMS,
 author = {Huybrechts, Daniel and Macr{\`i}, Emanuele and Stellari, Paolo},
 title = {Stability conditions for generic {K3} categories},
 journaltitle = {Compos. Math.},
 volume = {144}, year = {2008}, pages = {134--162},
 eprinttype = {arxiv}, eprint = {math/0608430}
}

@article{HuybrechtsChow,
  author       = {Huybrechts, Daniel},
  title        = {Chow groups of {K3} surfaces and spherical objects},
  journal      = {Journal of the European Mathematical Society},
  volume       = {12},
  number       = {6},
  year         = {2010},
  pages        = {1533--1551},
  doi          = {10.4171/JEMS/240},
  eprint       = {0809.2606},
  eprinttype   = {arxiv},
  eprintclass  = {math.AG}
}

\end{document}